\documentclass[12pt]{article}
\usepackage[a4paper,margin=1in]{geometry}
\usepackage{amsmath,amssymb,amsthm,mathtools,amsfonts}
\usepackage{booktabs,array,microtype}
\usepackage{xcolor}
\usepackage[hidelinks]{hyperref}
\hypersetup{pdftitle={Connectivity of Fixed-Distance Graphs on Rational Unit Spheres}}
\usepackage{enumitem}
\allowdisplaybreaks[2]
\theoremstyle{plain}
\newtheorem{theorem}{Theorem}[section]
\newtheorem{quotedtheorem}{Theorem}

\newtheorem{lemma}[theorem]{Lemma}
\newtheorem{proposition}[theorem]{Proposition}
\newtheorem{corollary}[theorem]{Corollary}
\theoremstyle{definition}

\newtheorem{example}[theorem]{Example}
\theoremstyle{remark}

\newcommand{\Q}{\mathbb Q}
\newcommand{\R}{\mathbb R}
\newcommand{\Z}{\mathbb Z}
\newcommand{\F}{\mathbb F}

\newcommand{\Sq}{\Q^\times/\Q^{\times2}}
\newcommand{\Norm}[1]{\lVert #1\rVert}
\newcommand{\ip}[2]{\langle #1,#2\rangle}
\newcommand{\nbr}{\operatorname{Nbr}}
\newcommand{\Stab}{\operatorname{Stab}}
\newcommand{\Comp}{\mathcal C}

\newcommand{\NN}{\mathcal N}

\newcommand{\cond}{\mathcal P}
\title{Connectivity of Fixed-Distance Graphs\\on Rational Unit Spheres}
\author{
Jiaxing Yang, 
Yiming Lei\thanks{Corresponding author},
Bing Dai\\
\small College of Mathematical Sciences, Bohai University, Jinzhou, 121000, China
}
\date{}
\begin{document}

\maketitle

\begin{abstract}
We consider fixed-distance graphs on rational unit spheres.
For a positive integer $n$ and a rational number $q$ with $0<q<4$,
let $\Gamma_{n,q}$ be the graph on the unit vectors in $\Q^n$ in
which two vertices are adjacent if and only if their squared
Euclidean distance is $q$.
We show that $\Gamma_{n,q}$ has an edge for every such $q$ if
and only if $n\geq5$, and that it is connected for every such
$q$ if and only if $n\geq6$.
In dimensions two, three and four we give necessary and sufficient
conditions for the existence of an edge. Using the spinor norm,
we show that $\Gamma_{2,q}$ and $\Gamma_{3,q}$ each have infinitely
many components. Each component of $\Gamma_{2,q}$ is an isolated
vertex, a cycle of length four or a two-way infinite path.
Let $v_2$ denote the $2$-adic valuation. The graph $\Gamma_{4,q}$
is connected only if $v_2(q)=0$. If $v_2(q)\geq2$, then
$\Gamma_{5,q}$ has infinitely many components.
\end{abstract}

\section{Introduction and notation}\label{sec:intro}

Let $n$ be a positive integer. Denote by $U_n$ the graph with
vertex set $\Q^n$ in which two vertices are adjacent if and only
if their Euclidean distance is one. In \emph{Unit-distance
graphs in rational $n$-spaces}, Chilakamarri proved the following
theorem.

\begin{quotedtheorem}[Chilakamarri {\cite[Theorems~2 and~3]{Chilakamarri1988}}]
\label{ext:ambient}
Let $n\geq1$ be an integer. Then $U_n$ is connected if and only if
$n\geq5$.
\end{quotedtheorem}

Let $O$ be the origin of $\Q^n$. The neighbourhood of $O$ in $U_n$
is the rational unit sphere
\[
 X_n=S^{n-1}(\Q)=
 \left\{(x_1,\ldots,x_n)\in\Q^n:
             \sum_{i=1}^n x_i^2=1\right\}.
\]
Let $x$ and $y$ be distinct neighbours of $O$. The path $x,O,y$
joins $x$ and $y$ in $U_n$. Can we join them by a path all of
whose vertices are neighbours of $O$? In other words, is the
subgraph of $U_n$ induced by $X_n$ connected?

Consider the vertex $e=(1,0,0)$ of $X_3$. A neighbour of $e$ in
this subgraph would be a common neighbour of $O$ and $e$ in $U_3$.
If $(a,b,d)$ were such a neighbour, we would have
\[
 a^2+b^2+d^2=1\qquad\hbox{and}\qquad (a-1)^2+b^2+d^2=1.
\]
Subtracting the two equations gives $2a-1=0$. Thus $a=1/2$ and
$b^2+d^2=3/4$. In a positive sum of two rational squares,
each prime congruent to $3$ modulo $4$ occurs to an even power
(Lemma~\ref{lem:two-squares}). Since $3$ occurs to the first
power in $3/4$, this equation has no rational solution. Hence $e$ is
isolated in the subgraph induced by $X_3$.

If we change the prescribed distance to $\sqrt2$, then $e$ and
$(0,1,0)$ are adjacent. Which distances occur between distinct
points of $X_n$? For each such distance, can any two points of
$X_n$ be joined by a path in $X_n$ all of whose edges have that
length?

The distance between two rational points need not be rational.
Its square, however, is always rational. We therefore prescribe
the square of the distance. For each $q\in\R$, let $\Gamma_{n,q}$
be the simple graph with vertex set $X_n$ in which two distinct
vertices $x$ and $y$ are adjacent if and only if
\begin{equation}\label{eq:adjacency}
                    \Norm{x-y}^2=q.
\end{equation}
In particular, $\Gamma_{n,1}$ is the subgraph of $U_n$ induced by
the neighbourhood of $O$.

\begin{proposition}\label{prop:range}
Let $n\geq1$ and $q\in\R$. If $q\notin\Q\cap(0,4]$, then
$\Gamma_{n,q}$ has no edges. The components of $\Gamma_{n,4}$
are the pairs $\{x,-x\}$, $x\in X_n$. In particular,
$\Gamma_{n,4}$ is connected if and only if $n=1$.
\end{proposition}
\begin{proof}
Let $x,y\in X_n$ be distinct. Then $\Norm{x-y}^2$ is a positive
rational number, since it is a nonzero sum of rational squares.
Also,
\[
       \Norm{x-y}^2+\Norm{x+y}^2=2\Norm{x}^2+2\Norm{y}^2=4.
\]
Hence $\Norm{x-y}^2\leq4$. Thus $\Gamma_{n,q}$ has no edges
if $q\leq0$, if $q>4$ or if $q$ is irrational.

Equality holds in $\Norm{x-y}^2\leq4$ if and only if $x+y=0$.
Thus the only neighbour of $x$ in $\Gamma_{n,4}$ is $-x$,
and each antipodal pair forms a component.

Now $X_1=\{-1,1\}$ consists of a single antipodal pair.
For $n\geq2$, there are infinitely many such pairs. Indeed, the
points
\begin{equation}\label{eq:circle-points}
 x(t)=\left(\frac{1-t^2}{1+t^2},\frac{2t}{1+t^2}\right),
 \qquad t\in\Q,
\end{equation}
belong to $X_2$, since $(1-t^2)^2+4t^2=(1+t^2)^2$. Write
$x(t)=(x_1(t),x_2(t))$. Since
\[
             1+x_1(t)=\frac{2}{1+t^2}>0,\qquad
             \frac{x_2(t)}{1+x_1(t)}=t,
\]
distinct values of $t$ give distinct points. Adjoining $n-2$ zero
coordinates gives infinitely many points of $X_n$ and hence
infinitely many antipodal pairs.
\end{proof}

Thus $\Gamma_{1,q}$ consists of a single edge if $q=4$ and of
two isolated vertices otherwise.

By Proposition~\ref{prop:range}, the only $q$ outside
$\Q\cap(0,4)$ for which $\Gamma_{n,q}$ has an edge is $4$.
In this case the edges form a perfect matching. Hence, unless
otherwise stated, we assume that
\[
                       q\in\Q\cap(0,4).
\]

Two unit vectors are at distance $\sqrt2$ if and only if they
are orthogonal. Godsil and Zaks~\cite[Lemma~1.2]{GodsilZaks}
proved that the chromatic number of $\Gamma_{3,2}$ is three.
They also showed that each colour class in their colouring is
dense in $S^2(\R)$. By Theorem~\ref{thm:n3} below, $\Gamma_{3,2}$
has infinitely many connected components.

What is the least dimension $n$ for which $\Gamma_{n,q}$ has
an edge for every $q\in\Q\cap(0,4)$? What is the least dimension
for which $\Gamma_{n,q}$ is connected for every such $q$?
To state our results we need the following notation.

Let $p$ be a prime and let $a$ be a nonzero rational number.
Write $a=p^k A/B$, where $k\in\Z$ and neither of the integers
$A$ and $B$ is divisible by $p$. The integer $k$ is the exponent of $p$
in the numerator of $a$ minus its exponent in the denominator.
This difference is unchanged when a common factor is cancelled.
We call $k$ the \emph{$p$-adic valuation} of $a$ and denote it
by $v_p(a)$. For example, $v_2(12/25)=2$
and $v_5(12/25)=-2$. For $a,b\in\Q\setminus\{0\}$, we have
\begin{equation}\label{eq:valuation-identities}
 v_p(ab)=v_p(a)+v_p(b),\qquad
 v_p(a/b)=v_p(a)-v_p(b),\qquad v_p(a^2)=2v_p(a).
\end{equation}

Our results on connectedness may be stated as follows.

\begin{theorem}\label{thm:summary}
Let $n$ be a positive integer and let $q$ be a rational number
with $0<q<4$. Then the following statements hold.
\begin{enumerate}[label=\textup{(\roman*)},leftmargin=2.2em]
\item If $n=1$, then $\Gamma_{1,q}$ consists of two isolated vertices.
\item If $n\in\{2,3\}$, then $\Gamma_{n,q}$ has infinitely many
 connected components.
\item If $n=4$ and $v_2(q)<0$, then $\Gamma_{4,q}$ has no edges.
 If $n=4$ and $v_2(q)\geq1$, then $\Gamma_{4,q}$ is disconnected.
\item If $n=5$, then $\Gamma_{5,q}$ has an edge. If, in addition,
 $v_2(q)\geq2$, then it has infinitely many connected components.
\item If $n\geq6$, then $\Gamma_{n,q}$ is connected.
\end{enumerate}
\end{theorem}

Part~(i) of Theorem~\ref{thm:summary} follows from
Proposition~\ref{prop:range}. In
Section~\ref{sec:edges} we determine when $\Gamma_{n,q}$ has an
edge. If it has an edge, we show in Section~\ref{sec:group} that
the component containing $(1,0,\ldots,0)$ is the orbit of this
vertex under a subgroup of the rational orthogonal group $O_n(\Q)$.
In Section~\ref{sec:3} we use the spinor norm to prove~(ii).
For~(iii) and~(iv) we compare the denominators of adjacent
vertices in Section~\ref{sec:45}.

For~(v) we use a result on quadratic forms given in
Section~\ref{sec:quadratic}. We show in Section~\ref{sec:high}
that any two distinct vertices sufficiently close to one another
have a common neighbour, and deduce that the graph is connected.
Corollary~\ref{cor:thresholds} answers the two questions concerning
the least dimensions.

\section{The existence of edges}\label{sec:edges}

Let $n\geq2$ and put $e=(1,0,\ldots,0)\in X_n$. We first find
all the neighbours of $e$. We then show that if $\Gamma_{n,q}$
has an edge, it has an edge incident with $e$.

Denote by $\ip{x}{y}$ the usual inner product of $x$ and $y$.
For $x,y\in X_n$, we have $\Norm{x}=\Norm{y}=1$ and hence
\[
 \Norm{x-y}^2=\ip{x}{x}-2\ip{x}{y}+\ip{y}{y}=2-2\ip{x}{y}.
\]
Put
\begin{equation}\label{eq:c-rho}
 c=1-\frac q2,\qquad
 \rho=1-c^2=\frac{q(4-q)}4.
\end{equation}
Then $-1<c<1$ and $\rho>0$, since $0<q<4$. By~\eqref{eq:adjacency},
\begin{equation}\label{eq:dot}
             x\sim y\quad\Longleftrightarrow\quad\ip{x}{y}=c,
\end{equation}
where $x\sim y$ means that $x$ and $y$ are adjacent.
Since $\ip{e}{y}=y_1$, the neighbours of $e$ are precisely the
unit vectors in $\Q^n$ with first coordinate $c$. A vector
$(c,z_2,\ldots,z_n)\in\Q^n$ belongs to $X_n$ if and only if
\begin{equation}\label{eq:rhosums}
                    \sum_{j=2}^n z_j^2=\rho.
\end{equation}
Since $c<1$, the vector so obtained is distinct from $e$. Thus
the neighbours of $e$ are in one-to-one correspondence with the
rational solutions of~\eqref{eq:rhosums}.

Denote by $O_n(\Q)$ the group of linear maps of $\Q^n$ onto
itself which preserve the inner product. Each such map preserves
norms and distances and hence maps $X_n$ onto itself and edges
to edges. We show that any vertex can be taken to $e$ by a map
in this group.

For $0\neq v\in\Q^n$, denote by $\tau_v$ the reflection in the
hyperplane perpendicular to $v$. Thus
\begin{equation}\label{eq:reflection-basic}
             \tau_v(x)=x-2\frac{\ip{x}{v}}{\ip{v}{v}}v.
\end{equation}
For $x\in\Q^n$, put
\[
              \lambda=\frac{\ip{x}{v}}{\ip{v}{v}},
              \qquad x_0=x-\lambda v.
\]
Since $\ip{v}{v}>0$, $\lambda$ is a well-defined rational number.
We have $\ip{x_0}{v}=\ip{x}{v}-\lambda\ip{v}{v}=0$. Thus
$\tau_v$ takes $x_0+\lambda v$ to $x_0-\lambda v$. Applying it
twice gives $x$ again, so $\tau_v$ is its own inverse.
Also, if $y=y_0+\mu v$ with $\ip{y_0}{v}=0$, then
\[
 \ip{\tau_v(x)}{\tau_v(y)}
   =\ip{x_0}{y_0}+\lambda\mu\ip{v}{v}=\ip{x}{y}.
\]
It follows that $\tau_v\in O_n(\Q)$.

Let $x\in X_n\setminus\{e\}$ and put $v=e-x$. The equality of
the norms of $e$ and $x$ gives
\[
       \ip{v}{v}=2-2\ip{e}{x}=2\ip{e}{v}.
\]
Substituting in~\eqref{eq:reflection-basic}, we obtain
$\tau_v(e)=e-v=x$. Since $\tau_v^2$ is the identity,
$\tau_v(x)=e$. If $x=e$, we use the identity map.

Thus, given $x,y\in X_n$, we may first take $x$ to $e$ and
then $e$ to $y$. That is, $O_n(\Q)$ acts transitively on $X_n$.
In particular, if $x\sim y$, any element taking $x$ to $e$ takes
$y$ to a neighbour of $e$.
In view of~\eqref{eq:rhosums}, we have proved the following
proposition.

\begin{proposition}\label{prop:edges}
Let $n\geq2$ and let $q\in\Q$ satisfy $0<q<4$. Then $\Gamma_{n,q}$
has an edge if and only if $\rho=q(4-q)/4$ is a sum of $n-1$
squares of rational numbers.
\end{proposition}

When $n=2$, equation~\eqref{eq:rhosums} reduces to $z_2^2=\rho$.
Thus $\Gamma_{2,q}$ has an edge if and only if $\rho$ is the square
of a rational number. In this case $e$ has precisely two neighbours,
$(c,\sqrt\rho)$ and $(c,-\sqrt\rho)$. By transitivity, every
vertex has degree two.

For $n=3$ we must determine which positive rational numbers are
sums of two rational squares. The primes congruent to $3$ modulo
$4$ play a special part in this question. We first recall two
elementary results.

\begin{quotedtheorem}[Fundamental theorem of arithmetic {\cite[Theorems~1 and~2]{HardyWright}}]
\label{ext:fta}
Every integer $N>1$ has a unique expression
\[
                  N=p_1^{a_1}\cdots p_s^{a_s},
\]
where $p_1<\cdots<p_s$ are primes and $a_1,\ldots,a_s$ are
positive integers.
\end{quotedtheorem}

\begin{quotedtheorem}[Fermat's little theorem {\cite[Theorem~71]{HardyWright}}]
\label{ext:flt}
Let $p$ be a prime and let $a$ be an integer. If $p\nmid a$, then
$a^{p-1}\equiv1\pmod p$.
\end{quotedtheorem}

Let $p$ be a prime. We call an integer $r$ a \emph{quadratic
residue modulo $p$} if $x^2\equiv r\pmod p$ for some integer $x$.

\begin{lemma}\label{lem:minus-one}
If $p$ is a prime congruent to $3$ modulo $4$, then $-1$ is not
a quadratic residue modulo $p$.
\end{lemma}
\begin{proof}
Suppose that $x^2\equiv-1\pmod p$. Then $p\nmid x$. Since
$p\equiv3\pmod4$, the integer $(p-1)/2$ is odd. Hence
\[
 x^{p-1}=(x^2)^{(p-1)/2}\equiv(-1)^{(p-1)/2}=-1\pmod p.
\]
By Theorem~\ref{ext:flt}, $x^{p-1}\equiv1\pmod p$. It follows
that $p\mid2$, contrary to $p\equiv3\pmod4$.
\end{proof}

\begin{quotedtheorem}[Fermat's two-square theorem {\cite[Theorem~251]{HardyWright}}]
\label{ext:two}
A prime $p$ is a sum of two squares of integers if and only if
$p=2$ or $p\equiv1\pmod4$.
\end{quotedtheorem}

Theorem~251 of~\cite{HardyWright} gives the assertion for
$p\equiv1\pmod4$. For the other primes, note that $2=1^2+1^2$
and that a square is congruent to $0$ or $1$ modulo $4$.
Hence a sum of two squares cannot be congruent to $3$ modulo $4$.

\begin{lemma}\label{lem:two-squares}
Let $r$ be a positive rational number. Then $r$ is a sum of two
rational squares if and only if $v_p(r)$ is even for every prime
$p\equiv3\pmod4$.
\end{lemma}
\begin{proof}
Suppose that $r=s^2+t^2$, where $s,t\in\Q$. Write $s=A/C$ and
$t=B/C$, where $A,B,C$ are integers and $C>0$. Then
\[
                    r=\frac{A^2+B^2}{C^2}.
\]
Let $p$ be a prime congruent to $3$ modulo $4$. Since $r>0$,
at least one of $A$ and $B$ is nonzero. Hence there is a largest
integer $m\geq0$ such that $p^m$ divides both $A$ and $B$.
Put $A=p^mA_0$ and $B=p^mB_0$. If $p$ divided both $A_0$ and $B_0$, then
$p^{m+1}$ would divide both $A$ and $B$, contrary to the choice
of $m$. We claim that
\begin{equation}\label{eq:prime-nondivides}
                  p\nmid A_0^2+B_0^2.
\end{equation}
For suppose that $A_0^2+B_0^2\equiv0\pmod p$. Interchanging
$A_0$ and $B_0$ if necessary, we may suppose that $p\nmid B_0$.
Then $B_0$ has an inverse $B_0^{-1}$ in the field $\F_p=\Z/p\Z$.
Multiplying the congruence by $(B_0^{-1})^2$, we obtain
\[
                   (A_0B_0^{-1})^2\equiv-1\pmod p,
\]
contrary to Lemma~\ref{lem:minus-one}. This proves
\eqref{eq:prime-nondivides}. Since
$A^2+B^2=p^{2m}(A_0^2+B_0^2)$, it follows from
\eqref{eq:valuation-identities} that
\[
                   v_p(r)=2m-2v_p(C),
\]
which is even.

Conversely, suppose that $v_p(r)$ is even for each prime
$p\equiv3\pmod4$. Write $r=A/B$, where $A$ and $B$ are relatively
prime positive integers. We shall express $AB$ as
a sum of two integer squares and divide by $B^2$. Since $AB=rB^2$,
for each prime $p\equiv3\pmod4$ we have
\[
                  v_p(AB)=v_p(r)+2v_p(B).
\]
Hence every prime congruent to $3$ modulo $4$ occurs to an even
power in $AB$. Let $D^2$ be the largest square dividing $AB$. In the
prime factorization of $AB/D^2$, each prime occurs just once.
These are precisely the primes occurring to an odd power in $AB$.
Thus, by Theorem~\ref{ext:fta},
\[
 AB=D^2\,2^\varepsilon p_1\cdots p_s,\qquad
 r=\left(\frac{D}{B}\right)^2 2^\varepsilon p_1\cdots p_s,
\]
where $D$ is a positive integer, $\varepsilon\in\{0,1\}$ and
$p_1,\ldots,p_s$ are distinct primes congruent to $1$ modulo $4$.
We take an empty product to be $1$. This also covers $AB=1$,
with $D=1$, $\varepsilon=0$ and $s=0$.

By Theorem~\ref{ext:two}, each $p_j$ is a sum of two integer
squares. So are $1=1^2+0^2$ and $2=1^2+1^2$. The identity
\begin{equation}\label{eq:two-square-identity}
 (a^2+b^2)(d^2+e^2)=(ad-be)^2+(ae+bd)^2
\end{equation}
shows that the product of two sums of two squares is again a sum
of two squares. Repeated application of~\eqref{eq:two-square-identity}
gives $2^\varepsilon p_1\cdots p_s=u^2+v^2$ for some $u,v\in\Z$.
Hence
\[
                    r=\left(\frac{Du}{B}\right)^2+
                      \left(\frac{Dv}{B}\right)^2.\qedhere
\]
\end{proof}

For $n=4$, Proposition~\ref{prop:edges} leads to the corresponding
question for three squares. We first state the criterion for
integers.\par\nopagebreak

\begin{quotedtheorem}[Legendre--Gauss three-square theorem {\cite[Theorem~1.4]{Nathanson}}]
\label{ext:three}
A positive integer $N$ is a sum of three squares of integers if and
only if $N$ is not of the form $4^a(8b+7)$ for nonnegative integers
$a$ and $b$.
\end{quotedtheorem}

We shall see that the exceptional form $4^a(8b+7)$ is preserved
when we clear denominators.

\begin{lemma}\label{lem:three-squares}
Let $r=A/B$, where $A$ and $B$ are positive integers. Then $r$ is
a sum of three rational squares if and only if $AB$ is not of the
form $4^a(8b+7)$ for nonnegative integers $a$ and $b$.
\end{lemma}
\begin{proof}
Suppose that $AB$ is not of the stated form. By
Theorem~\ref{ext:three}, there are integers $u,v,w$ such that
$AB=u^2+v^2+w^2$. Dividing by $B^2$, we obtain
\[
 \frac AB=\left(\frac uB\right)^2+
           \left(\frac vB\right)^2+
           \left(\frac wB\right)^2.
\]

Conversely, suppose that $A/B=x^2+y^2+z^2$ with $x,y,z\in\Q$.
Multiplication by $B^2$ gives $AB=(Bx)^2+(By)^2+(Bz)^2$.
Although $AB$ is an integer, the numbers $Bx,By,Bz$ need not be
integers. Let $D$ be a positive common denominator of these three
numbers. Then $DBx,DBy,DBz$ are integers and
\[
                 ABD^2=(DBx)^2+(DBy)^2+(DBz)^2.
\]
Suppose that $AB=4^a(8b+7)$ and write $D=2^kD_0$, where $D_0$
is odd. Then
\[
                   ABD^2=4^{a+k}(8b+7)D_0^2.
\]
Since the square of an odd integer is congruent to $1$ modulo $8$,
we have $(8b+7)D_0^2\equiv7\pmod8$. Hence $ABD^2$ is itself
of the form excluded by Theorem~\ref{ext:three}. This contradicts
the expression for $ABD^2$ as a sum of three integer squares.
\end{proof}

For $n\geq5$ we need at most four nonzero summands
in~\eqref{eq:rhosums}, by the following theorem.

\begin{quotedtheorem}[Lagrange's four-square theorem {\cite[Theorem~1.1]{Nathanson}}]
\label{ext:four}
Every nonnegative integer is a sum of four squares of integers.
\end{quotedtheorem}

We collect the conditions for the existence of an edge.

\begin{samepage}
\begin{proposition}\label{prop:low-edges}
Let $q=A/B$, where $A$ and $B$ are relatively prime positive
integers and $0<A<4B$. Put $\rho=q(4-q)/4$. Then the following
statements hold.
\begin{enumerate}[label=\textup{(\roman*)},leftmargin=2.2em]
\item $\Gamma_{2,q}$ has an edge if and only if $\rho$ is the
 square of a rational number.
\item $\Gamma_{3,q}$ has an edge if and only if $v_p(\rho)$ is
 even for every prime $p\equiv3\pmod4$.
\item $\Gamma_{4,q}$ has an edge if and only if $A(4B-A)$ is
 not of the form $4^a(8b+7)$ for nonnegative integers $a$ and $b$.
\item If $v_2(q)<0$, then $\Gamma_{4,q}$ has no edges.
 If $v_2(q)\in\{0,1\}$, then $\Gamma_{4,q}$ has an edge.
\item If $n\geq5$, then $\Gamma_{n,q}$ has an edge.
\end{enumerate}
\end{proposition}
\end{samepage}
\begin{proof}
Part~(i) follows from Proposition~\ref{prop:edges} with $n=2$.
For $n=3$, the same proposition shows that $\Gamma_{3,q}$ has
an edge if and only if $\rho$ is a sum of two rational squares.
Thus~(ii) follows from Lemma~\ref{lem:two-squares}.

For~(iii), substituting $q=A/B$ in the expression for $\rho$ gives
\begin{equation}\label{eq:rho-A-B}
                  \rho=\frac{A(4B-A)}{(2B)^2}.
\end{equation}
Multiplying each of three rational numbers by $2B$ multiplies
the sum of their squares by $(2B)^2$. Conversely, we may divide
each of them by $2B$. Hence $\rho$ is a sum of three rational
squares if and only if the positive integer $A(4B-A)$ is such a
sum. Apply Lemma~\ref{lem:three-squares} with denominator one
and then Proposition~\ref{prop:edges}.

For~(iv), divide $A(4B-A)$ by the highest power of $4$ dividing
it. By~(iii), $\Gamma_{4,q}$ has no edges if and only if the
quotient is congruent to $7$ modulo $8$.

If $v_2(q)<0$, then $B$ is even and $A$ is odd,
since $\gcd(A,B)=1$. Hence
\[
                   A(4B-A)\equiv-A^2\equiv7\pmod8.
\]
By~(iii), $\Gamma_{4,q}$ has no edges.

If $v_2(q)=0$, then $A$ and $B$ are both odd. Thus
\[
                  A(4B-A)=4AB-A^2\equiv4-1=3\pmod8.
\]
Since this integer is odd, no factor of $4$ has to be removed.
Hence $\Gamma_{4,q}$ has an edge.

If $v_2(q)=1$, then $A=2a$ with $a$ odd, and $B$ is odd. Now
\[
                    A(4B-A)=4a(2B-a).
\]
Since $aB$ is odd, $2aB$ is congruent to $2$ or $6$ modulo $8$.
Also $a^2\equiv1\pmod8$. Hence $a(2B-a)$ is congruent to $1$
or $5$ modulo $8$. Thus $4$ is the highest power of $4$ dividing
$A(4B-A)$, and the quotient is not congruent to $7$ modulo $8$.
Hence $\Gamma_{4,q}$ has an edge in this case also.

Finally, let $n\geq5$. By Theorem~\ref{ext:four}, there are
integers $u_1,u_2,u_3,u_4$ such that
\[
                   A(4B-A)=u_1^2+u_2^2+u_3^2+u_4^2.
\]
By~\eqref{eq:rho-A-B},
\[
                   \rho=\sum_{j=1}^4\left(\frac{u_j}{2B}\right)^2.
\]
Adjoining $n-5$ zeros gives a representation of $\rho$ as a sum
of $n-1$ rational squares. Proposition~\ref{prop:edges} gives~(v).
\end{proof}

If $v_2(q)\geq2$, the graph $\Gamma_{4,q}$ may have no edges.
We shall use the following example again in Section~\ref{sec:limits}.

\begin{example}\label{ex:n4-noedge}
Let $q=48/17$. Then $0<q<4$ and $v_2(q)=4$. Taking $A=48$
and $B=17$ in~\eqref{eq:rho-A-B}, we obtain
\[
 \rho=\frac{240}{289},\qquad
 A(4B-A)=48(68-48)=960=4^3\cdot15.
\]
Since $15\equiv7\pmod8$, it follows from
Proposition~\ref{prop:low-edges}(iii) that $\Gamma_{4,48/17}$
has no edges.
\end{example}

\section{The orthogonal group and connected components}\label{sec:group}

We now consider the connected components of $\Gamma_{n,q}$.
Let $n\geq2$ and put $e=(1,0,\ldots,0)$. Denote by $\nbr(x)$
the set of neighbours of $x$ and by $\Comp(x)$ the component
containing $x$. We identify a component with its vertex set.

Put $G=O_n(\Q)$. With respect to the standard basis an element
of $G$ is a rational $n\times n$ matrix $g$ satisfying $g^Tg=I_n$.
Indeed, $\ip{g(x)}{g(y)}=x^Tg^Tgy$, which equals $x^Ty$ for all
$x,y$ if and only if $g^Tg=I_n$. We write $gh(x)=g(h(x))$.
By Section~\ref{sec:edges}, $G$ acts transitively on $X_n$ and
each $g\in G$ preserves adjacency. If $g(e)=x$, then $g$ takes
$\Comp(e)$ onto $\Comp(x)$. Indeed, $g$ takes each path starting
at $e$ to a path starting at $x$, and $g^{-1}$ takes each path
starting at $x$ to one starting at $e$. It therefore suffices to
determine $\Comp(e)$.

Let $K$ be the stabilizer of $e$ in $G$. That is,
\[
               K=\Stab_G(e)=\{g\in G:g(e)=e\}.
\]
Each element of $K$ permutes the neighbours of $e$. To determine
which neighbours can be taken to one another, we consider the
action of $K$ on the orthogonal complement of $e$,
\[
 e^\perp=\{(0,x_2,\ldots,x_n):x_2,\ldots,x_n\in\Q\}.
\]

\begin{lemma}\label{lem:Kstructure}
The stabilizer $K$ is isomorphic to $O_{n-1}(\Q)$.
\end{lemma}
\begin{proof}
Let $g\in K$. If $v\in e^\perp$, then
\[
             \ip{g(v)}{e}=\ip{g(v)}{g(e)}=\ip{v}{e}=0.
\]
Hence $g(e^\perp)\subseteq e^\perp$. Since $g^{-1}\in K$,
the same argument applied to $g^{-1}$ gives the reverse inclusion.
Thus $g$ fixes the first basis vector and takes each of the
remaining basis vectors into $e^\perp$. Its matrix relative to
the decomposition
$\Q^n=\Q e\oplus e^\perp$ has the form
\[
                  g=\begin{pmatrix}1&0\\0&A\end{pmatrix}.
\]
Now $g^Tg=I_n$ if and only if $A^TA=I_{n-1}$. Thus
$A\in O_{n-1}(\Q)$ and, conversely, every $A\in O_{n-1}(\Q)$
gives an element $\operatorname{diag}(1,A)$ of $K$.
The map
\[
 K\longrightarrow O_{n-1}(\Q),\qquad
 \operatorname{diag}(1,A)\longmapsto A
\]
is therefore a bijection. Since multiplication of these block
matrices amounts to multiplication of their lower right blocks,
the map is an isomorphism.
\end{proof}

Suppose for the rest of this section that $\Gamma_{n,q}$ has
an edge. By transitivity, $e$ has a neighbour $a$. Choose one
such $a$ and put $u=e-a$. Then $\ip{u}{u}=q$ and
$\ip{e}{u}=1-c=q/2$. By~\eqref{eq:reflection-basic},
\begin{equation}\label{eq:tau-edge}
                 \tau_u(e)=e-2\frac{q/2}{q}u=e-u=a.
\end{equation}
Denote by $H$ the subgroup of $G$ generated by $K$ and $\tau_u$.
That is,
\begin{equation}\label{eq:Hdef}
                      H=\langle K,\tau_u\rangle\leq G.
\end{equation}
Since $K$ is closed under inverses and $\tau_u^{-1}=\tau_u$,
$H$ consists of all finite products of elements of $K$ and
copies of $\tau_u$, including the empty product. In particular,
$K\leq H$ and $a=\tau_u(e)$ belongs to the orbit
$H\cdot e=\{h(e):h\in H\}$.

We show that all the neighbours of $e$ can be obtained from
$a$ by applying elements of $K$.

\begin{lemma}\label{lem:Ktrans}
The group $K$ acts transitively on $\nbr(e)$.
\end{lemma}
\begin{proof}
Let $a_1=(c,z)$ and $a_2=(c,w)$ be neighbours of $e$, where
$z,w\in\Q^{n-1}$. By~\eqref{eq:rhosums},
\[
                    \ip{z}{z}=\ip{w}{w}=\rho.
\]
If $z=w$, the identity takes $a_1$ to $a_2$. Suppose therefore
that $z\neq w$ and put $v=z-w$. Since $z$ and $w$ have the same
norm,
\[
               \ip{v}{v}=2\rho-2\ip{z}{w}=2\ip{z}{v}.
\]
Hence the reflection $\tau_v$ in $\Q^{n-1}$ satisfies
\[
               \tau_v(z)=z-2\frac{\ip{z}{v}}{\ip{v}{v}}v
                        =z-v=w.
\]
By Lemma~\ref{lem:Kstructure}, $\operatorname{diag}(1,\tau_v)$
belongs to $K$. This element of $K$ takes $a_1$ to $a_2$.
\end{proof}

For a subgroup $L$ of $G$, denote by $G/L$ the set of left
cosets $gL=\{gh:h\in L\}$ of $L$ in $G$. We shall use the fact
that $g_1L=g_2L$ if and only if $g_2^{-1}g_1\in L$. Indeed,
both conditions say that $g_1=g_2h$ for some $h\in L$.
The number of left cosets is the \emph{index} of $L$ in $G$.
We use $G/L$ only as a set, so no assumption of normality is
needed.

\begin{proposition}\label{prop:components}
Suppose that $\Gamma_{n,q}$ has an edge and let $H$ be given
by~\eqref{eq:Hdef}. Then
\[
                  \Comp(e)=H\cdot e=\{h(e):h\in H\}.
\]
The connected components of $\Gamma_{n,q}$ are in one-to-one
correspondence with the left cosets of $H$ in $G$. In particular,
\begin{equation}\label{eq:Hiff}
 \Gamma_{n,q}\text{ is connected}\quad\Longleftrightarrow\quad H=G.
\end{equation}
\end{proposition}
\begin{proof}
We first show that
\begin{equation}\label{eq:neighbororbit}
                   \nbr(e)=\{k\tau_u(e):k\in K\}.
\end{equation}
Since $e\sim\tau_u(e)$ and each $k\in K$ fixes $e$, we have
$e\sim k\tau_u(e)$. Conversely, if $b\in\nbr(e)$, there is a
$k\in K$ such that $k(a)=b$, by Lemma~\ref{lem:Ktrans}.
By~\eqref{eq:tau-edge}, $b=k\tau_u(e)$.

For any $g\in G$, the map $g$ takes the neighbours of $e$
bijectively onto the neighbours of $g(e)$. Indeed, the inverse
map takes each neighbour of $g(e)$ back to a neighbour of $e$.
Thus~\eqref{eq:neighbororbit} gives
\[
              \nbr(g(e))=\{gk\tau_u(e):k\in K\}.
\]
Let $e=x_0,x_1,\ldots,x_m$ be a path. We show by induction that
$x_j=h_j(e)$ for some $h_j\in H$. We have $x_0=h_0(e)$ for
$h_0=I_n$. If $x_j=h_j(e)$ for some $h_j\in H$ and $j<m$, the
description of $\nbr(h_j(e))$ gives a $k_j\in K$ such that
\[
             x_{j+1}=h_jk_j\tau_u(e)=h_{j+1}(e),
             \qquad h_{j+1}=h_jk_j\tau_u\in H.
\]
In particular, $x_m\in H\cdot e$. Hence $\Comp(e)\subseteq H\cdot e$.

Conversely, let $h\in H$. Combining consecutive factors in $K$
and inserting the identity of $K$ where necessary, we may write
\[
            h=(k_0\tau_u)(k_1\tau_u)\cdots(k_{m-1}\tau_u)k_m,
            \qquad k_0,\ldots,k_m\in K.
\]
Here $m$ is the number of occurrences of $\tau_u$ in the
chosen product. The last factor $k_m$ fixes $e$, so it may be
omitted when evaluating $h(e)$. If $m=0$, we have $h(e)=e$.
Suppose that $m\geq1$. Put $h_0=I_n$ and $x_0=e$. For
$1\leq j\leq m$, let
\[
          h_j=(k_0\tau_u)\cdots(k_{j-1}\tau_u),\qquad x_j=h_j(e).
\]
Then $x_m=h(e)$. For $1\leq j\leq m$, apply $h_{j-1}$ to the
adjacent vertices $e$ and $k_{j-1}\tau_u(e)$. Their images are
\[
       h_{j-1}(e)=x_{j-1}\quad\hbox{and}\quad
       h_{j-1}k_{j-1}\tau_u(e)=x_j.
\]
Thus $x_0,x_1,\ldots,x_m$ is a walk from $e$ to $h(e)$.
If $x_i=x_j$ for some $i<j$, delete $x_{i+1},\ldots,x_j$.
The remaining sequence is a shorter walk with the same ends,
since $x_i=x_j$ is adjacent to $x_{j+1}$ when $j<m$. After
finitely many such deletions we obtain a path. Hence
$H\cdot e\subseteq\Comp(e)$, and equality follows.

We next show that the left cosets of $K$ correspond to vertices
and the left cosets of $H$ to components. For $g_1,g_2\in G$ we
have
\[
 g_1(e)=g_2(e)\quad\Longleftrightarrow\quad
 g_2^{-1}g_1\in K\quad\Longleftrightarrow\quad g_1K=g_2K.
\]
Thus the map
\begin{equation}\label{eq:GK}
 \Phi:G/K\longrightarrow X_n,\qquad \Phi(gK)=g(e),
\end{equation}
is well defined and one-to-one. It is onto by transitivity.
Moreover, $\Phi$ is $G$-equivariant. That is, left multiplication
by $h\in G$ on the cosets corresponds to applying $h$ to the
vertices, since
\[
                  \Phi((hg)K)=(hg)(e)=h\bigl(\Phi(gK)\bigr).
\]

Since $\Comp(e)=H\cdot e$, the component containing $g(e)$ is
\[
           g\bigl(\Comp(e)\bigr)=gH\cdot e=\{gh(e):h\in H\}.
\]
Thus equal cosets give the same component. Since every vertex
is of the form $g(e)$, the map $gH\mapsto\Comp(g(e))$ is onto.
To prove that it is one-to-one, suppose that $g_1(e)$ and $g_2(e)$
are in the same component. Then $g_1(e)=g_2h(e)$ for some $h\in H$.
By~\eqref{eq:GK}, we have $g_1K=g_2hK$. Hence $g_1=g_2hk$ for
some $k\in K$. Since $K\leq H$, we have $hk\in H$ and therefore
$g_1H=g_2H$. This proves the asserted correspondence. There is
just one left coset of $H$ in $G$ if and only if $H=G$.
\end{proof}

\section{Dimensions two and three}\label{sec:3}

We show that $\Gamma_{2,q}$ and $\Gamma_{3,q}$ each have
infinitely many components. When the graph has an edge, it
suffices by Proposition~\ref{prop:components} to show that $H$
has infinite index in $G$. We consider dimension three
first. The calculation for the stabilizer of $(1,0,0)$ in
$O_3(\Q)$ will be used in both dimensions.

\subsection{The spinor norm}

Suppose that $\theta$ is a homomorphism of $G$ into a group.
If $g_1H=g_2H$, then $g_2^{-1}g_1\in H$ and hence
\[
                   \theta(g_2)^{-1}\theta(g_1)\in\theta(H).
\]
Thus we may distinguish two cosets by showing that this last
condition fails. The homomorphism we shall use is the spinor
norm. We first describe the group in which it takes its values.

Let $\Q^\times$ be the multiplicative group of nonzero rational
numbers and put $\Q^{\times2}=\{t^2:t\in\Q^\times\}$. Denote by
$[a]$ the class of $a\in\Q^\times$ in the group of rational
square classes
\[
                       \mathcal S=\Sq.
\]
Thus $[a][b]=[ab]$, and $[a]=[b]$ if and only if $a=bt^2$ for
some $t\in\Q^\times$. For example, $[12]=[3]$ since $12=3\cdot2^2$.
The identity is $[1]$, and $[a]^2=[a^2]=[1]$. Thus each class
is its own inverse. If $a=bt^2$, then
\[
                         v_p(a)=v_p(b)+2v_p(t)
\]
for every prime $p$. Hence the parity of $v_p(a)$ is independent
of the representative $a$ of the square class. In particular,
two rational numbers whose valuations at some prime have
different parities represent different classes.

On $\Q^m$ we take the quadratic form $Q(v)=\ip{v}{v}$. The
reflection $\tau_v$ for $v\neq0$ is given by~\eqref{eq:reflection-basic}.
Note that $\tau_{tv}=\tau_v$ for $0\neq t\in\Q$, and that
$Q(tv)=t^2Q(v)$ gives $[Q(tv)]=[Q(v)]$. Thus the class $[Q(v)]$
is unchanged when we rescale the normal to the reflecting
hyperplane. For the orthogonal group of a quadratic form,
see~\cite[Ch.~4]{Voight}. We recall two results.

\begin{quotedtheorem}[Cartan--Dieudonn\'e {\cite[Theorem~2.7]{McCammondPaolini}}]
\label{ext:cd}
Let $m\geq1$ and let $g\in O_m(\Q)$. Then there are nonzero vectors
$v_1,\ldots,v_k\in\Q^m$, where $0\leq k\leq m$, such that
\[
                         g=\tau_{v_1}\cdots\tau_{v_k}.
\]
The empty product is the identity.
\end{quotedtheorem}

The factorization of $g$ into reflections need not be unique.
The square class of the product $Q(v_1)\cdots Q(v_k)$, however,
depends only on $g$.

\begin{quotedtheorem}[Spinor norm {\cite[Definition~2.8 and Theorem~2.10]{McCammondPaolini}}]
\label{ext:spinor}
Let $m\geq1$ and let $g\in O_m(\Q)$. If
$g=\tau_{v_1}\cdots\tau_{v_k}$, then
\[
              \theta_m(g)=\left[\prod_{j=1}^k\ip{v_j}{v_j}\right]
\]
is independent of the factorization of $g$ into reflections.
The map $\theta_m:O_m(\Q)\longrightarrow\mathcal S$ is the unique
group homomorphism satisfying
\[
                   \theta_m(\tau_v)=[\ip{v}{v}]
                            \qquad(0\neq v\in\Q^m).
\]
\end{quotedtheorem}

We take $m=3$ in Theorem~\ref{ext:spinor} and write $\theta=\theta_3$.
Thus the spinor norm
\begin{equation}\label{eq:spinor-map}
                  \theta:O_3(\Q)\longrightarrow\mathcal S
\end{equation}
satisfies $\theta(g_1g_2)=\theta(g_1)\theta(g_2)$ and
\begin{equation}\label{eq:spinor}
                \theta(\tau_v)=[\ip{v}{v}]
                            \qquad(0\neq v\in\Q^3).
\end{equation}
The choice of $Q$ matters here. Replacing $Q$ by $aQ$, where
$a\in\Q^\times$, leaves each reflection unchanged and multiplies
its spinor norm by $[a]$ (see~\cite[Remark~9.11]{SchulzePillot}).

Put $e=(1,0,0)$ and let $K$ be its stabilizer in $O_3(\Q)$.
For $0\neq w=(0,a,b)\in e^\perp$, the
reflection $\tau_w$ fixes $e$ and has spinor norm $[a^2+b^2]$.
It is convenient to express this sum of two squares as a norm.
Let $\Q(i)=\{a+bi:a,b\in\Q\}$, where $i^2=-1$.
For $z=a+bi$, write $\overline z=a-bi$ and put
\[
             N(z)=N_{\Q(i)/\Q}(z)=z\overline z=a^2+b^2.
\]
Since $\overline{z_1z_2}=\overline{z_1}\,\overline{z_2}$, we have
$N(z_1z_2)=N(z_1)N(z_2)$. Thus $z\mapsto[N(z)]$ is a homomorphism
from $\Q(i)^\times$ to $\mathcal S$. Denote its image by
\begin{equation}\label{eq:norm-subgroup}
             \NN=\{[N_{\Q(i)/\Q}(z)]:z\in\Q(i)^\times\}
                    \leq\mathcal S.
\end{equation}

\begin{lemma}\label{lem:stabilizer-image}
Let $K$ be the stabilizer of $(1,0,0)$ in $O_3(\Q)$. Then
$\theta(K)=\NN$ and $\NN$ is infinite.
\end{lemma}
\begin{proof}
Let $k\in K$. By Lemma~\ref{lem:Kstructure}, the restriction of
$k$ to $e^\perp$ belongs to $O_2(\Q)$. By Theorem~\ref{ext:cd},
this restriction is a product of reflections in the plane
$e^\perp$. A reflection with normal vector $(a_j,b_j)$ in the
plane extends to the reflection with normal vector
$w_j=(0,a_j,b_j)$ in $\Q^3$. Indeed, by~\eqref{eq:reflection-basic},
$\tau_{w_j}$ fixes $e$ and acts on the last two coordinates as
$\tau_{(a_j,b_j)}$. The product of these extensions agrees with
$k$ on both $\Q e$ and $e^\perp$ and hence is $k$.
By~\eqref{eq:spinor},
\[
       \theta(\tau_{w_j})=[a_j^2+b_j^2]=[N(a_j+b_ji)]\in\NN.
\]
Since $\NN$ is a subgroup, $\theta(k)\in\NN$. Conversely, for
each $a+bi\in\Q(i)^\times$, the reflection $\tau_{(0,a,b)}$
belongs to $K$ and has spinor norm $[N(a+bi)]$. Hence
\begin{equation}\label{eq:thetaK}
                          \theta(K)=\NN.
\end{equation}

It remains to show that $\NN$ is infinite. Every nonzero norm
$N(z)$ is positive. If $N(z)=A/B$ with $A,B$ positive integers,
then $AB=B^2N(z)$, so $[N(z)]=[AB]$. Thus every element of $\NN$
has a positive integer representative.

Suppose that $\NN$ is finite. Write $\NN=\{[d_1],\ldots,[d_s]\}$,
where each $d_j$ is a positive integer. Put $M=d_1\cdots d_s$.
Then
\[
               [M^2+1]=[N(M+i)]\in\NN.
\]
Since $M^2<M^2+1<(M+1)^2$, the integer $M^2+1$ is not a
square. By Theorem~\ref{ext:fta}, some prime $p$ occurs to an odd
power in $M^2+1$. The prime $p$ cannot divide $M$, since it would
then divide $(M^2+1)-M^2=1$. In particular, $v_p(d_j)=0$ for
every $j$. The parity of the valuation at $p$ now gives
$[M^2+1]\neq[d_j]$ for each $j$, contrary to our choice of the
$d_j$.
\end{proof}

\subsection{Dimension three}

Let $G=O_3(\Q)$ and suppose for the moment that $\Gamma_{3,q}$
has an edge. We first determine $\theta(H)$. Recall that
$H=\langle K,\tau_u\rangle$, where $u=e-a$ for a neighbour $a$
of $e$. Since $\ip{u}{u}=q$, we have
$\theta(\tau_u)=[q]$. Together with~\eqref{eq:thetaK}, this gives
\begin{equation}\label{eq:thetaH}
                    \theta(H)=\NN\langle[q]\rangle.
\end{equation}
Indeed, applying $\theta$ to a product of elements of $K$ and
copies of $\tau_u$ gives a product of elements of $\NN$ and
copies of $[q]$. Since $\mathcal S$ is abelian and $[q]^2=[1]$,
each such product has the form $[N(z)q^\varepsilon]$, where
$z\in\Q(i)^\times$ and $\varepsilon\in\{0,1\}$. Conversely,
choose $k\in K$ with $\theta(k)=[N(z)]$. Then
$\theta(k\tau_u^\varepsilon)=[N(z)q^\varepsilon]$.

We now consider the valuations of $N(z)$ at primes congruent
to $3$ modulo $4$.

\begin{lemma}\label{lem:norm-valuation}
Let $p$ be a prime congruent to $3$ modulo $4$. Then
\[
            v_p\bigl(N_{\Q(i)/\Q}(z)\bigr)\equiv0\pmod2
                         \qquad(z\in\Q(i)^\times).
\]
\end{lemma}
\begin{proof}
Write $z=(A+Bi)/C$, where $A,B,C$ are integers, $C>0$ and
$A,B$ are not both zero. Then
\begin{equation}\label{eq:gaussian-norm-fraction}
                N_{\Q(i)/\Q}(z)=\frac{A^2+B^2}{C^2}.
\end{equation}
By Lemma~\ref{lem:two-squares}, $v_p(A^2+B^2)$ is even.
By~\eqref{eq:gaussian-norm-fraction},
$v_p(N(z))=v_p(A^2+B^2)-2v_p(C)$ is also even.
\end{proof}

For example, if $z=(1+2i)/3$, then $N(z)=5/9$ and
$v_3(N(z))=-2$. Thus the valuation in the lemma may be negative.

\begin{theorem}\label{thm:n3}
For every rational number $q$ with $0<q<4$, the graph
$\Gamma_{3,q}$ has infinitely many connected components.
\end{theorem}
\begin{proof}
If $\Gamma_{3,q}$ has no edges, then each vertex forms a component
by itself. There are infinitely many vertices by~\eqref{eq:circle-points}.

Suppose now that $\Gamma_{3,q}$ has an edge, and let $H$ be as
in~\eqref{eq:Hdef}. Let $p$ be a prime such that $p\equiv3\pmod4$
and $v_p(q)=0$. Every class in $\theta(H)$ has a representative
$N(z)q^\varepsilon$ by~\eqref{eq:thetaH}. Its valuation at $p$ is
even by Lemma~\ref{lem:norm-valuation}, and multiplication by a
rational square preserves this parity. Thus, to show that two
left cosets $gH$ and $hH$ are distinct, it suffices to find
such a prime $p$ for which $\theta(h^{-1}g)$ has a representative
of odd valuation at $p$.

There are infinitely many primes congruent to $3$ modulo $4$.
For suppose that $p_1,\ldots,p_s$ are all these primes and put
\[
                         M=4p_1\cdots p_s-1.
\]
Then $M\equiv3\pmod4$. In the prime factorization of $M$
(Theorem~\ref{ext:fta}), all primes are odd. If each prime
congruent to $3$ modulo $4$ occurred to an even power, the product
would be congruent to $1$ modulo $4$. Hence some prime congruent
to $3$ modulo $4$ divides $M$. But $M\equiv-1\pmod{p_j}$ for
each $j$, contrary to the choice of $p_1,\ldots,p_s$.
Only finitely many primes divide the numerator or the denominator
of $q$ in lowest terms. For all other primes $p$ we have
$v_p(q)=0$. Hence the set
\[
       \cond=\{p\text{ prime}:p\equiv3\pmod4,\ v_p(q)=0\}
\]
is infinite.

For each $p\in\cond$ we seek a reflection whose spinor norm is
represented by an integer divisible by $p$ exactly once and by no
other prime in $\cond$. By~\eqref{eq:spinor}, it suffices to
choose such an integer $d_p$ which is a sum of three squares of
integers. Put
\begin{equation}\label{eq:dp}
 d_p=\begin{cases}
   p,&p\equiv3\pmod8,\\
   2p,&p\equiv7\pmod8.
 \end{cases}
\end{equation}
Since $p\equiv3\pmod4$, these are the only two possibilities.
In the second case $p$ itself is excluded by Theorem~\ref{ext:three},
whereas $2p\equiv6\pmod8$.
Thus $d_p$ is congruent to $3$ or $6$ modulo~$8$. In either case
$4\nmid d_p$ and $d_p\not\equiv7\pmod8$. By Theorem~\ref{ext:three},
there are integers $A_p,B_p,C_p$ such that
\[
                        d_p=A_p^2+B_p^2+C_p^2.
\]
Let $w_p=(A_p,B_p,C_p)$ and $g_p=\tau_{w_p}$. Since $d_p>0$,
$w_p\neq0$ and $g_p\in G$. Moreover,
\begin{equation}\label{eq:gp-spinor}
                  \theta(g_p)=[\ip{w_p}{w_p}]=[d_p].
\end{equation}

Let $p,r\in\cond$ with $p\neq r$. Suppose that $g_pH=g_rH$.
Then $g_r^{-1}g_p\in H$. By~\eqref{eq:gp-spinor} and the fact
that each square class is its own inverse,
\begin{equation}\label{eq:two-coset-spinor}
 \theta(g_r^{-1}g_p)=\theta(g_r)^{-1}\theta(g_p)
                    =[d_r]^{-1}[d_p]=[d_rd_p].
\end{equation}
Since $p$ is odd and $p\neq r$, we have $v_p(d_r)=0$, whether
$d_r=r$ or $d_r=2r$. Also $v_p(d_p)=1$. Thus $v_p(d_rd_p)=1$.

On the other hand, by~\eqref{eq:thetaH} and~\eqref{eq:two-coset-spinor},
$[d_rd_p]=[N(z)q^\varepsilon]$ for some $z\in\Q(i)^\times$ and
$\varepsilon\in\{0,1\}$. Equality of these square classes means
that $d_rd_p=N(z)q^\varepsilon t^2$ for some $t\in\Q^\times$.
Consequently,
\[
          1=v_p(d_rd_p)=v_p(N(z))+\varepsilon v_p(q)+2v_p(t).
\]
The first term on the right is even by Lemma~\ref{lem:norm-valuation},
the second is zero by the choice of $p$, and the third is even.
This contradicts $v_p(d_rd_p)=1$. The cosets $g_pH$, $p\in\cond$,
are therefore pairwise distinct. By Proposition~\ref{prop:components},
$\Gamma_{3,q}$ has infinitely many connected components.
\end{proof}

\begin{example}\label{ex:orthogonality}
Let $q=2$. Then $c=0$ and two vertices of $\Gamma_{3,2}$ are
adjacent if and only if they are orthogonal. Take $e=(1,0,0)$
and $a=(0,1,0)$. Since $\theta(\tau_{e-a})=[2]$ and
$2=N(1+i)$, we have $[2]\in\NN$. It follows
from~\eqref{eq:thetaH} that $\theta(H)=\NN$.

Let $w=(1,1,1)$ and $g=\tau_w$. Then
\[
 \theta(g)=[3],\qquad
 g(e)=e-\frac23w=\left(\frac13,-\frac23,-\frac23\right).
\]
Since $v_3(3)=1$, Lemma~\ref{lem:norm-valuation} gives
$[3]\notin\NN$. Hence $g\notin H$ and $gH\neq H$.
By Proposition~\ref{prop:components}, $e$ and $g(e)$ lie in
different components. In particular, there is no finite sequence
of rational unit vectors from $e$ to $g(e)$ in which every two
consecutive vectors are orthogonal.
\end{example}

\subsection{Dimension two}

The map $(x_1,x_2)\mapsto(0,x_1,x_2)$ identifies $\Gamma_{2,q}$
with an induced subgraph of $\Gamma_{3,q}$. This subgraph may
lie in a single component of $\Gamma_{3,q}$. For example, if
$q=2$, each of its vertices is adjacent to $(1,0,0)$. Thus
Theorem~\ref{thm:n3} alone does not give the result for the
circle. We use Lemma~\ref{lem:stabilizer-image}.

\begin{corollary}\label{cor:n2}
For every rational number $q$ with $0<q<4$, the graph
$\Gamma_{2,q}$ has infinitely many connected components.
\end{corollary}
\begin{proof}
If $\Gamma_{2,q}$ has no edges, the assertion follows
from~\eqref{eq:circle-points}. Suppose that it has an edge.
Let $K$ again denote the stabilizer of $(1,0,0)$ in $O_3(\Q)$.
By Lemma~\ref{lem:Kstructure}, the map
\[
       \iota:O_2(\Q)\longrightarrow K,\qquad
       \iota(g)=\operatorname{diag}(1,g)
\]
is an isomorphism. Put $\varphi=\theta\circ\iota$. By
Lemma~\ref{lem:stabilizer-image},
\[
                \varphi(O_2(\Q))=\theta(K)=\NN
\]
is infinite. We compare this image with that of the subgroup
corresponding to the component of $(1,0)$.

Let $e'=(1,0)$ and let $K'$ be its stabilizer in $O_2(\Q)$.
An element of $K'$ has the form $\operatorname{diag}(1,t)$ with
$t^2=1$. Hence $K'=\{I_2,\operatorname{diag}(1,-1)\}$. The nonidentity
element of $K'$ is taken by $\iota$ to the reflection with
normal vector $(0,0,1)$. Thus $\varphi(K')=\{[1]\}$.

Choose a neighbour $a'$ of $e'$ and put $u'=e'-a'$.
The reflection $\tau_{u'}$ in $\Q^2$ extends under $\iota$ to
the reflection with normal vector $(0,u')$ in $\Q^3$. Hence
\[
                  \varphi(\tau_{u'})=[\Norm{u'}^2]=[q].
\]
Put $H'=\langle K',\tau_{u'}\rangle$. Since $[q]^2=[1]$, we have
$\varphi(H')=\{[1],[q]\}$. These two classes coincide if $q$
is a rational square. In either case the image of each left coset
$gH'$ is the set $\varphi(g)\varphi(H')$ of at most two elements.
If $O_2(\Q)$ were the union of finitely many such cosets,
$\varphi(O_2(\Q))$ would be finite, contrary to
Lemma~\ref{lem:stabilizer-image}. Hence $H'$ has infinite index in $O_2(\Q)$.
The assertion now follows from Proposition~\ref{prop:components}.
\end{proof}

If $\Gamma_{2,q}$ has no edges, each component consists of a
single vertex. Otherwise each vertex has degree two. We now
determine which of these graphs have finite components.

\begin{proposition}\label{prop:circle}
Let $q\in\Q\cap(0,4)$ and suppose that $\Gamma_{2,q}$ has an
edge. If $q=2$, each component is a cycle of length four. If
$q\neq2$, each component is a two-way infinite path.
\end{proposition}
\begin{proof}
Identify $(x_1,x_2)\in X_2$ with $z=x_1+x_2i\in\Q(i)$. Then
$N(z)=1$. For $z,w\in X_2$ the squared distance between them
is $N(z-w)$. By Proposition~\ref{prop:low-edges}(i), $s=\sqrt\rho$
is rational. Since $\rho>0$, we have $s>0$. Put $\alpha=c+si$.
We have $N(\alpha)=c^2+s^2=1$, so $\overline\alpha=\alpha^{-1}$.
By~\eqref{eq:rhosums}, the two neighbours of $1$ are $\alpha$
and $\alpha^{-1}$.

For each $z\in X_2$, multiplication by $z$ maps $X_2$ onto
itself, with inverse given by multiplication by $\overline z$.
Moreover, for $u,v\in X_2$,
\[
                 N(zu-zv)=N(z)N(u-v)=N(u-v).
\]
Hence the neighbours of $z$ are $z\alpha$ and $z\alpha^{-1}$.
It follows that each step of a walk multiplies the current vertex
by $\alpha$ or by $\alpha^{-1}$. Conversely, by repeated
multiplication by one of these two numbers we can reach
$z\alpha^j$ from $z$ for any $j\in\Z$. Thus
\[
                   \Comp(z)=\{z\alpha^j:j\in\Z\}.
\]

If $q=2$, then $c=0$ and $s=1$, so $\alpha=i$. Its first four
powers are distinct and $i^4=1$. Since every vertex has just two
neighbours, the component is the cycle $z,iz,-z,-iz,z$.

We show that a repetition among the vertices $z\alpha^j$ is
possible only when $q=2$. Suppose that $z\alpha^k=z\alpha^\ell$
for some integers $k>\ell$. Cancelling $z\alpha^\ell$, we obtain
$\alpha^m=1$, where $m=k-\ell>0$. Put
$b=\alpha+\alpha^{-1}=2c$. We first show that $b$ is an integer.

Define polynomials $P_j$ by
\[
 P_0(T)=2,\qquad P_1(T)=T,\qquad
 P_{j+1}(T)=TP_j(T)-P_{j-1}(T)\quad(j\geq1).
\]
Each $P_j$ has integer coefficients. We have $P_1(T)=T$ and
$P_2(T)=T^2-2$. If $P_{j-1}$ and $P_j$ are monic of degrees
$j-1$ and $j$, respectively, then $TP_j(T)$ has leading term
$T^{j+1}$, which is unchanged on subtracting $P_{j-1}(T)$.
Hence $P_j$ is monic of degree $j$ for all $j\geq1$.

We have $P_j(b)=\alpha^j+\alpha^{-j}$ for $j=0,1$. If this holds
for $j-1$ and $j$, where $j\geq1$, then
\begin{align*}
 P_{j+1}(b)
   &=(\alpha+\alpha^{-1})(\alpha^j+\alpha^{-j})
            -(\alpha^{j-1}+\alpha^{-(j-1)})\\
   &=\alpha^{j+1}+\alpha^{-(j+1)}.
\end{align*}
Hence $P_m(b)=\alpha^m+\alpha^{-m}=2$.

Thus $b$ is a rational root of the monic polynomial $P_m(T)-2$.
Write $b=A/B$ with $A,B\in\Z$, $B>0$ and $\gcd(A,B)=1$.
Multiplying $P_m(A/B)-2=0$ by $B^m$, we see that every term
except the leading term $A^m$ is divisible by $B$. Hence
$B\mid A^m$, so $B=1$. This proves that $b$ is an integer.

Since $-1<c<1$, we have $-2<b<2$ and hence $b\in\{-1,0,1\}$.
If $b=\pm1$, then $s^2=1-c^2=3/4$. This is impossible, since
$v_3(3/4)=1$ whereas $v_3(s^2)=2v_3(s)$ is even. Thus $b=0$,
which gives $c=0$ and $q=2$.

For $q\neq2$ the vertices $z\alpha^j$, $j\in\Z$, are therefore
distinct. The two neighbours of $z\alpha^j$ are $z\alpha^{j-1}$
and $z\alpha^{j+1}$. Hence $\Comp(z)$ is a two-way infinite path.
\end{proof}

\section{Dimensions four and five}\label{sec:45}

We now consider the denominators of adjacent vertices. For
$x\in X_n$, write
\begin{equation}\label{eq:primitive}
 x=\frac1D(a_1,\ldots,a_n),\qquad
 \gcd(D,a_1,\ldots,a_n)=1,
\end{equation}
where $a_1,\ldots,a_n$ are integers and $D$ is a positive integer.
We call~\eqref{eq:primitive} a \emph{primitive representation} of
$x$. To obtain one, take any positive common denominator and
divide it and all the numerators by their greatest common divisor.

Let $M$ be any positive integer for which $Mx\in\Z^n$. We claim
that $D\mid M$. Since $Ma_j/D$ is an integer, $D\mid Ma_j$ for
each $j$. Let $p$ be a prime divisor of $D$. If $p$ divided all
the $a_j$, it would be a common divisor of $D,a_1,\ldots,a_n$,
contrary to~\eqref{eq:primitive}. Choose $j$ with $p\nmid a_j$.
For this $j$ we have
\[
              v_p(D)\leq v_p(Ma_j)=v_p(M)+v_p(a_j)=v_p(M).
\]
This holds for every prime divisor of $D$, so $D\mid M$.
In particular, if $D'$ is the denominator in another primitive
representation of $x$, then $D\mid D'$. Interchanging the two
representations gives $D'\mid D$, so $D=D'$. We call $D$ the
\emph{primitive denominator} of $x$.

Since $x\in X_n$, we have
\begin{equation}\label{eq:primitiveeq}
                        a_1^2+\cdots+a_n^2=D^2.
\end{equation}
Partition $X_n$ according to the parity of $D$. For certain
values of $q$ we shall show that no edge joins the two classes.
By~\eqref{eq:dot}, it suffices to show that vertices in different
classes cannot have inner product $c=1-q/2$.

A rational number is a \emph{$2$-adic integer} if it can be
written with an odd denominator. Thus $a\in\Q$ is a $2$-adic
integer if and only if $a=0$ or $v_2(a)\geq0$. A nonzero
rational number $a$ is a \emph{$2$-adic unit} if $v_2(a)=0$.
That is, both numerator and denominator of $a$ in lowest terms
are odd. For example, $3/5$ is a $2$-adic unit, $2/3$ is a
$2$-adic integer with positive valuation, and $1/2$ is not a
$2$-adic integer.

\subsection{Dimension four}

\begin{lemma}\label{lem:n4parity}
Let $x,y\in X_4$ have primitive denominators $D,E$, respectively.
If $D$ is odd and $E$ is even, then $\ip{x}{y}\neq0$ and
$v_2(\ip{x}{y})<0$.
\end{lemma}
\begin{proof}
Let
\[
       x=\frac1D(a_1,a_2,a_3,a_4),\qquad
       y=\frac1E(b_1,b_2,b_3,b_4)
\]
be primitive representations. An odd square is congruent to $1$
modulo $4$ and an even square to $0$ modulo $4$. Hence, on
reducing~\eqref{eq:primitiveeq} modulo $4$, we see that the number
of odd $a_j$ is congruent to $D^2\equiv1\pmod4$. Of the integers from
$0$ to $4$ only $1$ is congruent to $1$ modulo $4$. Hence
exactly one of the $a_j$ is odd.

Similarly, the number of odd $b_j$ is congruent to $E^2$ modulo
$4$. Since $E$ is even, either none or all four of the $b_j$
are odd. If they were all even, then $2$ would divide $E$ and
each $b_j$, contrary to~\eqref{eq:primitive}. Hence all four
$b_j$ are odd.

Put $N=\sum_{j=1}^4a_jb_j$. Exactly one term in this sum is odd.
Thus $N$ is odd and in particular is nonzero. It follows that
\[
 \ip{x}{y}=\frac{N}{DE}\neq0,\qquad
 v_2(\ip{x}{y})=v_2(N)-v_2(D)-v_2(E)=-v_2(E)<0.\qedhere
\]
\end{proof}

\begin{theorem}\label{thm:n4negative}
Let $q$ be a rational number with $0<q<4$. If $v_2(q)\geq1$,
then $\Gamma_{4,q}$ is disconnected.
\end{theorem}
\begin{proof}
Since $v_2(q/2)=v_2(q)-1\geq0$, we may write $q/2=A/B$ with
$B$ odd. Then $c=1-q/2=(B-A)/B$ is a $2$-adic integer.
This includes the case $q=2$, when $c=0$.

Let $x,y\in X_4$ have primitive denominators of different
parities. Interchanging $x$ and $y$ if necessary, we may suppose
that the denominator of $x$ is odd. By Lemma~\ref{lem:n4parity},
$\ip{x}{y}$ is nonzero and has negative $2$-adic valuation.
Hence $\ip{x}{y}\neq c$. By~\eqref{eq:dot}, $x$ and $y$ are
not adjacent.
It follows that the parity of the primitive denominator is the
same at the two ends of each edge and hence along every path.

The vertices
\[
 e=(1,0,0,0),\qquad
 b=\left(\frac12,\frac12,\frac12,\frac12\right)
\]
have primitive denominators $1$ and $2$, respectively. Thus
there is no path from $e$ to $b$ in $\Gamma_{4,q}$.
\end{proof}

If $v_2(q)<0$, then $\Gamma_{4,q}$ has no edges by
Proposition~\ref{prop:low-edges}(iv). Together with
Theorem~\ref{thm:n4negative}, this shows that $\Gamma_{4,q}$
is connected only if $v_2(q)=0$.
For $v_2(q)=1$ the graph has an edge by
Proposition~\ref{prop:low-edges}(iv). For $q=48/17$ it has none
by Example~\ref{ex:n4-noedge}.

\subsection{Dimension five}

Consider a vertex with even primitive denominator. In dimension
four all four numerators are odd. In dimension five exactly one
numerator is even. We shall need to know the position of this
even numerator when we form the inner product.

\begin{lemma}\label{lem:n5parity}
Let $x,y\in X_5$ have primitive denominators $D,E$, respectively.
If $D$ is odd and $E$ is even, then $\ip{x}{y}$ is not a $2$-adic
unit. That is, either $\ip{x}{y}=0$ or $v_2(\ip{x}{y})\neq0$.
\end{lemma}
\begin{proof}
Let
\[
      x=\frac1D(a_1,\ldots,a_5),\qquad
      y=\frac1E(b_1,\ldots,b_5)
\]
be primitive representations. Put $N=\sum_{j=1}^5a_jb_j$.
Then $\ip{x}{y}=N/(DE)$. If $N=0$, the assertion holds.
Suppose, therefore, that $N\neq0$. Since $D$ is odd,
\[
           v_2(\ip{x}{y})=v_2(N)-v_2(E).
\]
It suffices to show that $v_2(N)\neq v_2(E)$. We first determine
the parities of the $a_j$ and the $b_j$.

Let $r$ be the number of odd $a_j$ and let $s$ be the number of
$a_j$ congruent to $2$ modulo $4$. An odd square is congruent to
$1$ modulo $8$. The square of an even integer is congruent to $4$
or $0$ modulo $8$ according as the integer is congruent to $2$
or $0$ modulo $4$. Since $D$ is odd, we have
\[
               r+4s\equiv\sum_{j=1}^5a_j^2=D^2\equiv1\pmod8.
\]
It follows that $r\equiv1\pmod4$. Thus $r=1$ or $r=5$. If $r=5$,
then $s=0$ and $r+4s=5$, a contradiction. Hence $r=1$ and
$4s\equiv0\pmod8$, so $s$ is even. Let $a_i$ be the unique
odd numerator.

Since $E$ is even, $\sum_{j=1}^5b_j^2=E^2\equiv0\pmod4$.
Thus the number of odd $b_j$ is a multiple of four. Since $E$ is
even, primitivity excludes the possibility that all five $b_j$
are even. Hence four of the $b_j$ are odd.
Let $b_k$ be the unique even numerator.

If $k\neq i$, then $a_ib_i$ is odd and every other term of
$N$ is even. Hence $v_2(N)=0<v_2(E)$. We may therefore suppose
that $k=i$. In this case every term of $N$ is even. To decide
whether $4$ divides $N$, we reduce the sum modulo $4$.

For $j\neq i$, $a_j$ is even and $b_j$ is odd. Thus
$a_jb_j\equiv a_j\pmod4$, since $a_j(b_j-1)$ is divisible by $4$.
Exactly $s$ of these $a_j$ are congruent to $2$ modulo $4$, and
$s$ is even. Hence
\[
      \sum_{j\neq i}a_jb_j\equiv2s\equiv0\pmod4,\qquad
      N\equiv a_ib_i\pmod4.
\]
Also, the four odd squares $b_j^2$ with $j\neq i$ have sum
congruent to $4$ modulo $8$. Consequently
\[
                         b_i^2\equiv E^2-4\pmod8.
\]

Suppose first that $v_2(E)=1$. Then $E^2\equiv4\pmod8$, so
$b_i^2\equiv0\pmod8$. An even integer congruent to $2$ modulo $4$
has square congruent to $4$ modulo $8$. Hence $4\mid b_i$.
Since $N\equiv a_ib_i\pmod4$, we obtain $4\mid N$. It follows
that $v_2(N)\geq2>v_2(E)$.

Suppose next that $v_2(E)\geq2$. Then $E^2\equiv0\pmod8$, so
$b_i^2\equiv4\pmod8$ and $b_i\equiv2\pmod4$. Since $a_i$ is
odd, we obtain $N\equiv a_ib_i\equiv2\pmod4$. Thus
$v_2(N)=1<v_2(E)$. In both cases the two valuations are
different.
\end{proof}

\begin{samepage}
\begin{theorem}\label{thm:n5negative}
Let $q$ be a rational number with $0<q<4$. If $v_2(q)\geq2$,
then $\Gamma_{5,q}$ has an edge and is disconnected.
\end{theorem}
\begin{proof}
Since $v_2(q/2)=v_2(q)-1\geq1$, we may write $q/2=A/B$, where
$A$ is even and $B$ is odd. Then
\[
                          c=1-\frac q2=\frac{B-A}{B}
\]
is a $2$-adic unit, since both $B-A$ and $B$ are odd.
If two vertices are adjacent, their inner product is $c$ by
\eqref{eq:dot}. If their primitive denominators had different
parities, Lemma~\ref{lem:n5parity} would imply that this inner
product is not a $2$-adic unit. Hence the primitive denominators
of adjacent vertices have the same parity.

Thus every path whose initial vertex has odd primitive denominator
consists entirely of vertices with odd primitive denominators.
In particular, the vertices
\[
       (1,0,0,0,0),\qquad
       \left(\frac12,\frac12,\frac12,\frac12,0\right)
\]
belong to different components, since their primitive denominators
are $1$ and $2$, respectively. The existence of an edge follows
from Proposition~\ref{prop:low-edges}(v).
\end{proof}
\end{samepage}

For $v_2(q)\geq2$ each parity class is therefore a union of
components. We now consider the exponent of $2$ in the primitive
denominator. This exponent is bounded on each component and
unbounded on the whole vertex set.

\begin{theorem}\label{thm:n5infinite}
Let $q$ be a rational number with $0<q<4$. If $v_2(q)\geq2$,
then $\Gamma_{5,q}$ has infinitely many connected components.
\end{theorem}
\begin{proof}
Denote by $D(x)$ the primitive denominator of $x\in X_5$.
We show first that $v_2(D(x))$ is bounded on each connected
component of $\Gamma_{5,q}$.

Let $e=(1,0,0,0,0)$. Since $D(e)=1$, the proof of
Theorem~\ref{thm:n5negative} shows that $D(y)$ is odd for every
$y\in\Comp(e)$. Now let $C$ be any component and choose $z\in C$.
By transitivity, there is a $g\in O_5(\Q)$ such that $g(e)=z$.
Since both $g$ and $g^{-1}$ take paths to paths, $g$ maps
$\Comp(e)$ onto $\Comp(z)=C$.

Fix $g$ and choose a positive common denominator $M$ for its
entries. For any $x\in C$, put $y=g^{-1}(x)$. Then $y\in\Comp(e)$,
so $D(y)$ is odd. Since $Mg$ is an integer matrix and $D(y)y$
is an integer vector, we have
\[
                      MD(y)x=(Mg)(D(y)y)\in\Z^5.
\]
By the divisibility property proved after~\eqref{eq:primitive},
$D(x)\mid MD(y)$. Since $D(y)$ is odd, we have
\[
                v_2(D(x))\leq v_2(MD(y))=v_2(M).
\]
The same $g$ and $M$ serve for every $x\in C$. Hence the bound
$v_2(M)$ may depend on the component $C$ but is independent of
the choice of $x$ in $C$.

We next show that $v_2(D(x))$ is unbounded on $X_5$. Let $k$ be
a positive integer. By Theorem~\ref{ext:four}, there are integers
$a_1,a_2,a_3,a_4$ such that
\[
                   a_1^2+a_2^2+a_3^2+a_4^2=4^k-1.
\]
Put
\[
                 x_k=\frac1{2^k}(1,a_1,a_2,a_3,a_4).
\]
Then $\Norm{x_k}^2=(1+4^k-1)/4^k=1$. Since the first numerator
is $1$, the displayed representation is primitive. Hence
$D(x_k)=2^k$ and $v_2(D(x_k))=k$.

If there were only finitely many components, the largest of
their bounds would be a bound for $v_2(D(x))$ on $X_5$.
Choosing $k$ greater than this bound gives a contradiction.
\end{proof}

Thus $\Gamma_{4,q}$ is connected only if $v_2(q)=0$, and
$\Gamma_{5,q}$ is connected only if $v_2(q)\leq1$.
We do not prove the converses here.

\section{Positive definite rational quadratic forms}\label{sec:quadratic}

To find a neighbour of $e$ we prescribed one coordinate and
wrote $\rho$ as a sum of $n-1$ rational squares. To find a common
neighbour of two linearly independent vertices $x$ and $y$, we
shall need a vector of prescribed squared norm in the subspace
perpendicular to both $x$ and $y$. This subspace has dimension
$n-2$ over $\Q$. A rational basis need not be orthonormal, and
normalizing a rational vector may involve division by an irrational
number. We therefore consider the quadratic form which expresses
the squared norm in an arbitrary rational basis.

Let $U$ be a vector space of finite dimension $d$ over $\Q$.
With respect to a basis of $U$, a quadratic form $G$ on $U$ may
be written as $G(u)=u^{\mathsf T}Au$, where $A$ is a symmetric
$d\times d$ matrix over $\Q$ and $u$ denotes the column of
coordinates of the vector. We say that $G$ is \emph{nondegenerate}
if $\det A\neq0$. We call $G$ \emph{positive definite} if
$u^{\mathsf T}Au>0$ for every nonzero real column $u$, and
\emph{indefinite} if $u^{\mathsf T}Au$ takes both positive and
negative values over $\R$. These properties are independent of
the choice of basis. Indeed, a change of basis replaces $A$ by
$P^{\mathsf T}AP$ for an invertible matrix $P$. We have
\[
  \det(P^{\mathsf T}AP)=(\det P)^2\det A,\qquad
  u^{\mathsf T}(P^{\mathsf T}AP)u=(Pu)^{\mathsf T}A(Pu).
\]
Since $P$ is invertible, $Pu$ runs through all nonzero real
columns as $u$ does.

We shall use the following theorem.

\begin{quotedtheorem}[Meyer {\cite[Ch.~IV, Sec.~3.2, Corollary~2 to Theorem~8]{Serre}}]
\label{ext:meyer}
Let $U$ be a vector space of finite dimension $d\geq5$ over $\Q$
and let $G$ be a nondegenerate indefinite quadratic form on $U$.
Then there exists $u\in U\setminus\{0\}$ such that $G(u)=0$.
\end{quotedtheorem}

A quadratic form $F$ on $V$ is said to \emph{represent} $r$ if
$F(w)=r$ for some $w\in V$. By adjoining one variable we can use
Theorem~\ref{ext:meyer} to obtain the following result.

\begin{lemma}\label{lem:rational-representation}
Let $F$ be a positive definite quadratic form on a vector space
$V$ of dimension $m\geq4$ over $\Q$. Then $F$ represents every
positive rational number.
\end{lemma}
\begin{proof}
Let $r$ be a positive rational number. The equation $F(w)=r$
has a solution in $V$ if and only if
\[
                         F(v)=rt^2
\]
has a solution with $v\in V$ and $0\neq t\in\Q$. Indeed, from
a solution $w$ we obtain $(v,t)=(w,1)$. Conversely, if $t\neq0$,
then $w=t^{-1}v$ satisfies $F(w)=t^{-2}F(v)=r$.

To obtain such a pair $(v,t)$, consider the quadratic form $G$
on $V\oplus\Q$ given by
\[
                          G(v,t)=F(v)-rt^2.
\]
Let $A$ be the matrix of $F$ in a basis of $V$. If $Av=0$, then
$F(v)=v^{\mathsf T}Av=0$, whence $v=0$ by positive definiteness.
Thus $A$ is nonsingular.

The matrix of $G$ in the extended basis is
$\operatorname{diag}(A,-r)$ and has determinant $-r\det A\neq0$.
Hence $G$ is nondegenerate. Also, for $v\neq0$,
\[
                      G(v,0)=F(v)>0,\qquad G(0,1)=-r<0,
\]
so $G$ is indefinite.

Since $\dim(V\oplus\Q)=m+1\geq5$, Theorem~\ref{ext:meyer} gives
a nonzero vector $(v,t)\in V\oplus\Q$ such that $F(v)=rt^2$.
Here we use positive definiteness once more. If $t=0$, then
$F(v)=0$ and hence $v=0$, contrary to the choice of $(v,t)$.
Thus $t\neq0$ and $w=t^{-1}v\in V$ satisfies
\[
                         F(w)=t^{-2}F(v)=r.\qedhere
\]
\end{proof}

The bound on $m$ is best possible. Indeed, $7=4^0(8\cdot0+7)$.
By Lemma~\ref{lem:three-squares}, the positive definite form
$x_1^2+x_2^2+x_3^2$ does not represent $7$ over $\Q$.

\section{Connectedness in dimensions at least six}\label{sec:high}

Let $n\geq6$. A pair of distinct vertices with a common neighbour
can be joined by a path of length two. We first give a condition
on their inner product which guarantees such a neighbour. We
then show that any two vertices can be joined by a finite
sequence of vertices in which consecutive terms satisfy this
condition. Recall that $c=1-q/2$ and $-1<c<1$.

\begin{lemma}\label{lem:common}
Let $n\geq6$ and let $x,y\in X_n$ be distinct. If
\begin{equation}\label{eq:threshold}
                         \ip{x}{y}>2c^2-1,
\end{equation}
then $x$ and $y$ have a common neighbour in $\Gamma_{n,q}$.
\end{lemma}
\begin{proof}
Put $t=\ip{x}{y}$. Since $\Norm{x-y}^2=2-2t>0$, we have $t<1$.
Also, $t>2c^2-1\geq-1$. Thus $-1<t<1$.
If $x$ and $y$ were linearly dependent, then $y=x$ or $y=-x$,
since both are unit vectors. This would give $t=1$ or $t=-1$.
Hence $x$ and $y$ are linearly independent.

By~\eqref{eq:dot}, we seek a vector $z\in\Q^n$ of norm one such
that
\begin{equation}\label{eq:common-linear}
                         \ip{z}{x}=\ip{z}{y}=c.
\end{equation}
Since the two prescribed inner products are equal, we first
try a multiple of $x+y$. We have
\[
                  \ip{x+y}{x}=1+t=\ip{x+y}{y}.
\]
As $1+t>0$, the vector
\begin{equation}\label{eq:z0}
                         z_0=\frac{c}{1+t}(x+y)
\end{equation}
satisfies~\eqref{eq:common-linear}. Since $c,t\in\Q$ and $x,y\in\Q^n$,
$z_0$ is rational. By~\eqref{eq:z0},
\[
 \Norm{z_0}^2=\frac{c^2}{(1+t)^2}\Norm{x+y}^2
             =\frac{c^2(2+2t)}{(1+t)^2}=\frac{2c^2}{1+t}.
\]

Let
\[
              W=\{w\in\Q^n:\ip{w}{x}=\ip{w}{y}=0\}.
\]
If $z$ satisfies~\eqref{eq:common-linear}, then
$\ip{z-z_0}{x}=c-c=0$ and $\ip{z-z_0}{y}=c-c=0$. Hence
$z-z_0\in W$. Conversely, adding any $w\in W$ to $z_0$ leaves
both inner products unchanged. Thus the set of solutions of the
two linear equations is $z_0+W$.

Since $z_0$ is a linear combination of $x$ and $y$, we have
$\ip{z_0}{w}=0$ for every $w\in W$. Consequently,
\[
                    \Norm{z_0+w}^2=\frac{2c^2}{1+t}+\Norm{w}^2.
\]
It therefore suffices to find a vector in $W$ whose squared norm
is
\begin{equation}\label{eq:missingnorm}
                         r=1-\frac{2c^2}{1+t}.
\end{equation}
The hypothesis~\eqref{eq:threshold} gives $1+t>2c^2$. Hence
$r=(1+t-2c^2)/(1+t)$ is a positive rational number.

We verify the hypotheses of Lemma~\ref{lem:rational-representation}
for the form $F(w)=\ip{w}{w}$ on $W$. The coefficient matrix of the equations
defining $W$ has rows $x^{\mathsf T}$ and $y^{\mathsf T}$. Since
$x$ and $y$ are linearly independent, this matrix has rank two.
Thus $\dim_{\Q}W=n-2\geq4$.

Let $w_1,\ldots,w_{n-2}$ be a basis of $W$ over $\Q$. In this
basis the matrix of $F$ is $(\ip{w_i}{w_j})_{i,j}$, which is
symmetric and has rational entries. To check positive definiteness
we must also consider real coefficients. The matrix with columns
$w_1,\ldots,w_{n-2}$ has a nonzero minor of order $n-2$ over $\Q$.
The same minor is nonzero over $\R$. Hence these columns are
linearly independent over $\R$ as well. For real numbers
$\lambda_1,\ldots,\lambda_{n-2}$, not all zero, we therefore have
\[
 \sum_{i,j=1}^{n-2}\lambda_i\lambda_j\ip{w_i}{w_j}
    =\biggl\lVert\sum_{j=1}^{n-2}\lambda_jw_j\biggr\rVert^2>0.
\]
Thus $F$ is positive definite.

By Lemma~\ref{lem:rational-representation}, there exists $w\in W$
with $\ip{w}{w}=r$. Put $z=z_0+w$. By~\eqref{eq:missingnorm},
\[
                     \Norm{z}^2=\frac{2c^2}{1+t}+r=1.
\]
The vector $z$ is rational, has norm one and satisfies
\eqref{eq:common-linear}. Since $c<1$, it is distinct from
both $x$ and $y$. By~\eqref{eq:dot}, it is a common neighbour
of $x$ and $y$.
\end{proof}

Since $\Norm{x-y}^2=2-2\ip{x}{y}$, condition~\eqref{eq:threshold}
holds whenever $x$ and $y$ are sufficiently close. We shall
approximate points on a path on the real unit sphere by rational
points on the same sphere.

\begin{lemma}\label{lem:dense}
For every $n\geq2$, $X_n$ is dense in the real unit sphere
$S^{n-1}(\R)$.
\end{lemma}
\begin{proof}
We use the following extension of~\eqref{eq:circle-points}.
For $t=(t_2,\ldots,t_n)\in\R^{n-1}$, put $T=\sum_{j=2}^n t_j^2$
and let
\[
           f(t)=\left(\frac{1-T}{1+T},
                  \frac{2t_2}{1+T},\ldots,\frac{2t_n}{1+T}\right).
\]
Then
\[
                 \Norm{f(t)}^2=\frac{(1-T)^2+4T}{(1+T)^2}=1.
\]
In particular, $f(t)\in X_n$ whenever $t\in\Q^{n-1}$.

Let $y=(y_1,\ldots,y_n)\in S^{n-1}(\R)$. If $y_1=-1$, then
$y=(-1,0,\ldots,0)\in X_n$. Suppose therefore that $y_1\neq-1$.
Put $t_j=y_j/(1+y_1)$ for $2\leq j\leq n$. Since $\Norm{y}=1$,
we have
\[
        T=\frac{1-y_1^2}{(1+y_1)^2}=\frac{1-y_1}{1+y_1},
        \qquad 1+T=\frac{2}{1+y_1}.
\]
Consequently $(1-T)/(1+T)=y_1$ and $2t_j/(1+T)=y_j$ for
$2\leq j\leq n$. Thus $f(t)=y$.

For each positive integer $k$ choose $t^{(k)}\in\Q^{n-1}$ with
$|t_j^{(k)}-t_j|<1/k$ for each $j$. Such a choice is possible
since $\Q$ is dense in $\R$. Then
$\Norm{t^{(k)}-t}\leq\sqrt{n-1}/k$, so $t^{(k)}\to t$.
The map $f$ is continuous since $1+T$ never vanishes. Hence
$f(t^{(k)})\to f(t)=y$, and each $f(t^{(k)})$ belongs to $X_n$.
\end{proof}

To ensure that finitely many points on the path suffice, we use
the following form of the theorem on uniform continuity.

\begin{quotedtheorem}[Heine--Cantor {\cite[Theorem~4.19]{Rudin}}]
\label{ext:hc}
Let $\gamma:[0,1]\longrightarrow\R^n$ be continuous. For every
$\varepsilon>0$, there exists $\delta>0$ such that for all
$s,t\in[0,1]$,
\[
        |s-t|<\delta\quad\Longrightarrow\quad
        \Norm{\gamma(s)-\gamma(t)}<\varepsilon.
\]
\end{quotedtheorem}

\begin{theorem}\label{thm:n6}
Let $n\geq6$ and let $q$ be a rational number with $0<q<4$.
Then $\Gamma_{n,q}$ is connected.
\end{theorem}
\begin{proof}
Let $x,y\in X_n$ with $x\neq y$. Put
\[
             \alpha=2c^2-1,\qquad
             \varepsilon=\sqrt{2(1-\alpha)}.
\]
By~\eqref{eq:c-rho}, $\varepsilon^2=4(1-c^2)=q(4-q)>0$.
For any two real unit vectors $v,w$ we have
$\Norm{v-w}^2=2-2\ip{v}{w}$. Thus
\[
             \ip{v}{w}>\alpha
            \quad\Longleftrightarrow\quad
             \Norm{v-w}<\varepsilon.
\]
By Lemma~\ref{lem:common}, any two distinct vertices at distance
less than $\varepsilon$ can be joined by a path of length two.
It therefore suffices to find a finite sequence of rational unit
vectors from $x$ to $y$ in which consecutive vectors are less than
$\varepsilon$ apart. The same $\varepsilon$ works for every pair
of vertices, since it depends only on $q$.

We first join $x$ and $y$ by a continuous path
$\gamma:[0,1]\longrightarrow S^{n-1}(\R)$. If $y\neq-x$, let
\[
                \gamma(t)=\frac{(1-t)x+ty}{\Norm{(1-t)x+ty}}.
\]
The denominator is one at either end of the interval. If it
vanishes for some $0<t<1$, then $(1-t)x=-ty$. Taking norms gives
$1-t=t$, whence $t=1/2$ and $y=-x$, a contradiction. Thus
$\gamma$ is continuous, has norm one at every point and joins
$x$ to $y$.

If $y=-x$, choose a real unit vector $u$ perpendicular to $x$.
Such a vector exists since $x^\perp$ has dimension $n-1$.
Neither $x$ nor $y$ is antipodal to $u$. The same formula gives
a path from $x$ to $u$ and one from $u$ to $y$. Traversing the
first on $[0,1/2]$ and the second on $[1/2,1]$ gives the required
path. Both pieces take the value $u$ at $t=1/2$.

We next choose finitely many points on the path. We require
successive points to be at Euclidean distance less than
$\varepsilon/3$ so that each may be moved by less than
$\varepsilon/3$ while keeping successive points less than
$\varepsilon$ apart.

Apply Theorem~\ref{ext:hc} to $\gamma$ with $\varepsilon/3$ in
place of $\varepsilon$. Choose a positive integer $m$ such that
$1/m<\delta$, where $\delta$ is given by that theorem, and put
$t_j=j/m$ for $0\leq j\leq m$. Then
\[
          \Norm{\gamma(t_{j-1})-\gamma(t_j)}<\frac{\varepsilon}{3}
                           \qquad(1\leq j\leq m).
\]
In particular,
\begin{equation}\label{eq:real-shortchain}
                \ip{\gamma(t_{j-1})}{\gamma(t_j)}>\alpha
                           \qquad(1\leq j\leq m).
\end{equation}

We now replace the interior points by rational unit vectors,
keeping the two ends fixed. Put $x_0=x$ and $x_m=y$. For each
$j$ with $1\leq j<m$, choose $x_j\in X_n$ such that
$\Norm{x_j-\gamma(t_j)}<\varepsilon/3$. This is possible by
Lemma~\ref{lem:dense}. The same inequality holds at $j=0,m$,
since the distance there is zero. By the triangle inequality,
\begin{align*}
 \Norm{x_{j-1}-x_j}
 &\leq \Norm{x_{j-1}-\gamma(t_{j-1})}
      +\Norm{\gamma(t_{j-1})-\gamma(t_j)}
      +\Norm{\gamma(t_j)-x_j}\\
 &<\frac{\varepsilon}{3}+\frac{\varepsilon}{3}
      +\frac{\varepsilon}{3}=\varepsilon.
\end{align*}
Thus the inequalities in~\eqref{eq:real-shortchain} hold also
for the chosen rational points. That is,
\begin{equation}\label{eq:rational-shortchain}
                       \ip{x_{j-1}}{x_j}>\alpha
                            \qquad(1\leq j\leq m).
\end{equation}

If two consecutive terms are equal, delete one of them.
The distances to the preceding and following terms are unchanged.
Continue until consecutive terms are distinct. Renumber the
remaining terms, again writing $m$ for the last index. The ends
are still $x$ and $y$, and~\eqref{eq:rational-shortchain} still
holds. By Lemma~\ref{lem:common}, for each $j$ there is a common neighbour
$z_j$ of $x_{j-1}$ and $x_j$. Thus
\[
                 x=x_0,z_1,x_1,z_2,x_2,\ldots,z_m,x_m=y
\]
is a walk in $\Gamma_{n,q}$. If a vertex occurs twice, we may
delete the closed part of the walk between these occurrences.
Each deletion shortens the walk, so after finitely many deletions
we obtain a path from $x$ to $y$. Hence $\Gamma_{n,q}$ is connected.
\end{proof}

For example, let $n=6$ and $q=2$, and let $e_1,e_2,e_3$ be the
first three standard basis vectors of $\Q^6$. Then $c=0$ and
$\ip{e_1}{e_2}=0>-1=2c^2-1$. The vector $e_3$ is perpendicular
to both $e_1$ and $e_2$, so $e_1,e_3,e_2$ is a path of length two
in $\Gamma_{6,2}$.

\section{Concluding remarks}\label{sec:limits}

We have now proved Theorem~\ref{thm:summary}. Part~(i) follows
from Proposition~\ref{prop:range}, and part~(ii) from
Theorem~\ref{thm:n3} and Corollary~\ref{cor:n2}. For~(iii) we
use Proposition~\ref{prop:low-edges}(iv) and
Theorem~\ref{thm:n4negative}. Part~(iv) follows from
Proposition~\ref{prop:low-edges}(v) and Theorem~\ref{thm:n5infinite},
and part~(v) is Theorem~\ref{thm:n6}.

We return to the neighbourhood of the origin in $U_n$.
For $q=1$ we have $\rho=3/4$ and $v_3(\rho)=1$. Thus
$\Gamma_{3,1}$ has no edges by Proposition~\ref{prop:low-edges}(ii).
An edge in dimension one or two would give an edge in dimension
three by adjoining zero coordinates. Hence $\Gamma_{1,1}$ and
$\Gamma_{2,1}$ also have no edges. On the other hand,
\[
           (1,0,0,0)\quad\hbox{and}\quad
           \left(\frac12,\frac12,\frac12,\frac12\right)
\]
are unit vectors at squared distance $4(1/2)^2=1$. Adjoining
$n-4$ zero coordinates gives an edge in every dimension $n\geq4$.
Thus the neighbourhood of the origin in $U_n$ induces a graph
with an edge if and only if $n\geq4$. For $n\geq6$ this graph is connected by
Theorem~\ref{thm:n6}. Since translations are automorphisms of
$U_n$, the same assertions hold for the neighbourhood of any
vertex.

\begin{samepage}
We now allow $q$ to vary. The following corollary answers the two
questions concerning the least dimensions in Section~\ref{sec:intro}.

\begin{corollary}\label{cor:thresholds}
Let $q$ be a real number.
\begin{enumerate}[label=\textup{(\roman*)},leftmargin=2.2em]
\item If $n\geq5$, then $\Gamma_{n,q}$ has an edge if and only if
 $q\in\Q\cap(0,4]$.
\item If $n\geq6$, then $\Gamma_{n,q}$ is connected if and only if
 $q\in\Q\cap(0,4)$.
\end{enumerate}
Both lower bounds on $n$ are best possible.
\end{corollary}
\begin{proof}
For $q\in\Q\cap(0,4)$, the assertions follow from
Proposition~\ref{prop:low-edges}(v) and Theorem~\ref{thm:n6},
respectively. By Proposition~\ref{prop:range}, $\Gamma_{n,4}$
is a disjoint union of infinitely many edges in these dimensions.
Thus $q=4$ belongs to the range in~(i) and is excluded from
the range in~(ii). If $q\notin\Q\cap(0,4]$, there are no edges.
Since $e$ and $-e$ are distinct vertices, the graph is then
disconnected.

To see that both bounds are best possible, take $q=48/17$.
By Example~\ref{ex:n4-noedge}, $\Gamma_{4,q}$ has no edges.
An edge in any smaller dimension would give one in dimension
four upon adjoining zero coordinates. Thus $\Gamma_{n,q}$ has
no edges for $1\leq n\leq4$. In dimension five the graph has
an edge by Proposition~\ref{prop:low-edges}(v). Since
$v_2(48/17)=4$, it has infinitely many components by
Theorem~\ref{thm:n5infinite}. Hence five is the least dimension
in~(i) and six is the least dimension in~(ii).
\end{proof}
\end{samepage}

\end{document}